\documentclass[11pt]{amsart}
\usepackage[margin=1in]{geometry}
\usepackage{mathtools,amssymb,microtype}
\usepackage[hidelinks,pdftitle={Local dynamics of Monge-Ampere reconstruction near the ball in every fixed dimension}]{hyperref}
\newtheorem{theorem}{Theorem}[section]
\newtheorem{proposition}[theorem]{Proposition}
\newtheorem{lemma}[theorem]{Lemma}

\DeclareMathOperator{\cof}{cof}
\title[Reconstruction near the ball]{Local dynamics of Monge--Amp\`ere reconstruction\\
near the ball in every fixed dimension}
\date{Research note for independent verification, December 2026}
\begin{document}
\begin{abstract}
For the reconstruction taking a prescribed gradient image to the centered
domain of a Monge--Amp\`ere eigenfunction, we give a proof of local
attraction to pairs of polar ellipsoids in every fixed dimension $n\ge2$.
The map from target radius to source support function gains
$2/(n+2)$ angular derivatives near the ball. A product estimate for
spherical harmonic components controls the determinant of the tangential
curvature matrix with a single power weight $t^n$. Matching the
degenerate collar to an interior Dirichlet solution yields a quadratic
remainder in the stronger output norm. Passing to radial coordinates
and balancing volume and covariance bounds the error at iterate $j$ by
$C m_3^{-j}$ times the initial perturbation, where $m_3^{-1}$ is the magnitude of the third
spherical harmonic multiplier. Small cubic harmonic perturbations attain this geometric rate.
An integral over all level surfaces recovers the target's radial density;
in the plane it determines a weighted average of level supports up to translation.
\end{abstract}
\author{Kaicheng Fan}
\address{School of Mathematics, Qufu Normal University, Qufu, Shandong 273165, China}
\maketitle
\section{Statement}
In the plane, stretching the unit disk by
$\operatorname{diag}(e^\varepsilon,e^{-\varepsilon})$ gives radial
function $1+\varepsilon\cos(2\theta)+O(\varepsilon^2)$. Reconstruction
exchanges this ellipse with its polar, reversing the sign of the second
mode at first order. Modes of degrees three and higher shrink at each
linearized step. We ask whether a nonelliptical initial shape also
approaches an alternating pair and how fast the deviations decay.

Let $B$ be the open unit ball in $\mathbb R^n$ and use length units in which
$\lambda=\lambda(B)$. For a bounded convex open target $P$ with centroid
zero, let $T_\lambda(P)$ denote the centered source $\Omega$ solving
\[
 \det D^2u=\lambda(-u)^n,\qquad u|_{\partial\Omega}=0,\qquad
 Du(\Omega)=P.
\]
We use the actual open gradient image; a closed convex target specifies
its interior. Existence and uniqueness in this normalization are due to Collins and
Firester \cite[Theorem~5.1]{CF}, who ask about the iteration in their
Question~5.1. The ball eigenfunction $U=U(r)$ is normalized by $U'(1)=1$,
so $T_{\lambda(B)}(B)=B$. To recover physical units, if $u$ has source
$\Omega$, gradient image $P$, and eigenvalue $\lambda_0$, then for $R>0$
\[
\begin{array}{c|ccc}
 \text{potential} &\text{source} &\text{gradient image} &\text{eigenvalue}\\ \hline
 R^2u(x/R) &R\Omega& RP& R^{-2n}\lambda_0\\
 R u(x/R) &R\Omega& P& R^{-2n}\lambda_0 .
\end{array}
\]
Indeed $D[c\,u(x/R)]=(c/R)Du(x/R)$ and its Hessian is
$(c/R^2)D^2u(x/R)$. The first row takes the fixed unit ball to
the fixed ball of radius $R_\lambda=(\lambda(B)/\lambda)^{1/(2n)}$.
The second gives the change of source for a prescribed target.

Write $d=n-1$ and $\alpha=2/(n+2)$. Take an integer $k\ge10$ when
$n=2$ and $k\ge n+10$ when $n\ge3$.
For $L_\ell=\ell(\ell+n-2)$ let $\Pi_\ell$ be the orthogonal projection
onto the spherical harmonics of that degree on the round unit sphere.
Use the squared norm $\sum_{\ell\ge0}(1+\ell)^{2k}\|\Pi_\ell f\|_2^2$
on $H^k$. Here $\rho_P$ is the distance to the boundary on a ray from
the origin and $h_K(\theta)=\sup_{x\in K}x\cdot\theta$.

\begin{theorem}\label{thm:orbit}
Fix $n,k$ as above and let $P_0$ be a bounded open convex target with
centroid zero. If $\|\rho_{P_0}-1\|_{H^k}$ is sufficiently small,
the iterates $P_{j+1}=T_\lambda(P_j)$ satisfy, for some $A\in SL(n,\mathbb R)$,
\[
 P_{2j}\longrightarrow AB,\qquad P_{2j+1}\longrightarrow A^{-\mathsf T}B
\]
in the $H^k$ norm of radial functions. At iterate $i\ge0$ the distance
to its respective limit in this norm is at most
$C_{n,k}m_3^{-i}\|\rho_{P_0}-1\|_{H^k}$.
Here $m_3>1$ is the degree-three slope of Lemma~\ref{lem:modes}.
In every neighborhood of the ball there are smooth initial targets for which
the corresponding lower bound holds at every iterate, with a positive constant
depending only on $n,k$.
Every two-cycle with one member in this neighborhood is an ellipsoid pair.
\end{theorem}

\begin{theorem}\label{thm:map}
In a neighborhood of $1$, the map $\rho_P\mapsto h_{T_\lambda(P)}$
on centered targets has a $C^2$ extension $H^k\to H^{k+\alpha}$.
Its derivative $M$ at the ball, for the extension constructed below,
has multipliers $0$ on constants and degree one, $-1$ on degree two,
and $-1/m_\ell$ for $\ell\ge3$, where $m_\ell$ increases strictly and
$m_\ell\asymp_n \ell^\alpha$. Moreover,
\begin{equation}\label{eq:strongsupport}
 \|h_{T_\lambda(P)}-1-M(\rho_P-1)\|_{H^{k+\alpha}}
 \le C_{n,k}\|\rho_P-1\|_{H^k}^2 .
\end{equation}
\end{theorem}

At angular frequency $N$, the normal second derivative balances $N^2t^n$
on the scale $t\asymp N^{-\alpha}$. In the angular determinant we put the
single weight $t^n$ on the factor of highest degree $N$. If the other degrees
sum to $J$, then the output degree $\ell$ satisfies $|\ell-N|\le J$, and
their lower Sobolev norms absorb the width of this frequency interval
(Lemma~\ref{lem:collar}).

For input size $\eta=\|\rho_P-1\|_{H^k}$, the support-function remainder
in \eqref{eq:strongsupport} is $O(\eta^2)$ in $H^{k+\alpha}$.
Changing the output to radial coordinates gives an $O(\eta^{1+\alpha})$
remainder in $H^k$ (Lemma~\ref{lem:nd-chart}), which suffices for the
contraction in Theorem~\ref{thm:orbit}. All estimates are for fixed $n$.

\section{The support function of a regular level}
Let $t=-u$, let $h(t,\theta)$ be the support of the sublevel
$\{u\le-t\}$, and write $g_S$ for the metric of the round sphere.
Put $Q(h)=\nabla_S^2h+h g_S$, viewed as a tangent endomorphism.
At a positively curved level its point of outer normal $\theta$ is
$X=h\theta+\nabla_S h$, and $Du(X)=p\theta$ with $p=-1/h_t$.
The tangential derivatives of $X$ give $Q(h)$; its $t$ derivative
has normal component $h_t$. The Jacobian quotient for $Du$ is therefore
$p^{n-1}p_t/(h_t\det Q(h))$. It follows that
\begin{equation}\label{eq:collar}
 h_{tt}+\lambda t^n(-h_t)^{n+2}\det Q(h)=0,\qquad
 h_t(0,\theta)=-1/\rho_P(\theta).
\end{equation}
Equivalently $\partial_t(p^{n+1})=-(n+1)\lambda t^n\det Q(h)$. This divergence
identity also determines an integral over the whole range of levels.
For a reconstructed potential let $m=-\min u$, $x_*=\arg\min u$, and
$K_t=\{x:u(x)\le-t\}$ for $0<t<m$. With $S_{K_t}$ the surface area
measure of $K_t$ and $d\theta$ the standard sphere measure, the
integrated equation reads
\begin{equation}\label{eq:all-level-measure}
 (n+1)\lambda\int_0^m t^n\,dS_{K_t}(\theta)\,dt
       =\rho_P(\theta)^{\,n+1}\,d\theta .
\end{equation}
Here is a proof that also covers nonsmooth outer boundaries. Let $\phi$
be continuous on the sphere. The interior eigenfunction is smooth with
positive definite Hessian \cite[Theorem~1.1]{Le}; its gradient is a
diffeomorphism onto $P$, and $Du/|Du|$ is the outer level normal $\nu$
away from $x_*$. Polar integration, the change of variables $y=Du(x)$,
and the coarea formula give
\[
\begin{aligned}
 \frac1{n+1}\int_{\mathbb S^{n-1}}\rho_P^{\,n+1}\phi\,d\theta
 &=\int_P |y|\phi(y/|y|)\,dy\\
 &=\lambda\int_\Omega(-u)^n|Du|\phi(Du/|Du|)\,dx\\
 &=\lambda\int_0^m t^n\int_{\partial K_t}\phi(\nu)\,
             d\mathcal H^{n-1}\,dt .
\end{aligned}
\]
The integrand at $Du=0$ is set to zero. Boundedness of $P$ bounds
$|Du|$; the coarea integral thus includes the full interval by
exhaustion. The inner integral is the defining action of $S_{K_t}$.

For $n=2$ the curvature measure is $(h+h_{\theta\theta})\,d\theta$.
Writing $H_*(\theta)=\int_0^m t^2h(t,\theta)\,dt$, we obtain
\begin{equation}\label{eq:all-level-planar}
             3\lambda(1+\partial_\theta^2)H_*=\rho_P^3
             \qquad\text{in distributions on the circle}.
\end{equation}
The level supports are uniformly bounded, so the angular derivatives
may be transferred to the test function before integrating in $t$.
The first harmonics are exactly the translation ambiguity.
Concretely $3H_*/m^3$ is the support function of a convex body $Z$.
If $K=T_\lambda(P)$, convexity gives $x_*+(1-t/m)(K-x_*)\subset K_t
\subset K$. Averaging the supports with weight $3t^2/m^3$ yields
$x_*+\tfrac14(K-x_*)\subset Z\subset K$.

In the local construction below the boundary condition in
\eqref{eq:collar} is imposed first and the actual gradient image
verified after matching. Let $H(t)$ denote the radius at level
$U=-t$ of the reference solution. The reference ball is smooth up to
the boundary \cite{LS}. Its radial equation
$U''(U'/r)^{n-1}=\lambda(-U)^n$ yields $U''(1)=0$ and
$U''(r)\asymp(1-r)^n$ near $r=1$. Thus $H(0)=1$, $H'(0)=-1$,
with $H>0$ and $H'<0$ on a short fixed interval.

\section{A fixed collar in arbitrary dimension}

Put $s=k-\alpha$. The assumed range of $k$ gives $s-2>d/2+1$ for
products and $s>d/2+5$ for interior regularity, including $n=2$, $k=10$.
Let $\Pi_l$ be the $L^2$-orthogonal projection onto spherical harmonics
of degree $l$ on $S^d$, put $L_l=l(l+n-2)$, and write
$\langle l\rangle=1+l$. Define the Sobolev norms using the squared weights
$\langle l\rangle^{2s}$. For $0\le t\le T$ use the Banach spaces
\[
 \|f\|_{Y_b}^2=
 \sum_{l\ge0}\langle l\rangle^{2b}
       \sup_{0\le t\le T}\|\Pi_l f(t)\|_{L^2(S^d)}^2,\qquad
 \|v\|_{X_s}=\|v\|_{Y_s}+\|v_t\|_{Y_s}+\|v_{tt}\|_{Y_s}
                 +\|t^n(1-\Delta_S)v\|_{Y_s}.
\]
Each block is continuous in time in $Y_b$ and twice continuously
differentiable in $X_s$. Completeness follows by taking limits in
each finite-dimensional block and in the corresponding weighted sequence
spaces. The order of the time supremum and frequency sum will be used below.

\begin{lemma}\label{lem:collar}
Let $H(t)$ be the support radius of the radial reference solution,
$H(0)=1$, $H'(0)=-1$. For $T>0$ sufficiently small and fixed,
prescribe $h_t(0)=-1+g$ and $h(T)=H(T)+b$. In neighborhoods of zero
in $H^{s+\alpha}(S^d)\times H^{s+2}(S^d)$ and $X_s$ there is a unique
solution $h=H+v$ of \eqref{eq:collar}. The maps $(g,b)\mapsto v$
and $(g,b)\mapsto v(0)$ are real analytic with values in $X_s$ and
$H^{s+2\alpha}$, respectively. Their remainders after linearization
at zero are bounded in these norms by
$C(\|g\|_{H^{s+\alpha}}+\|b\|_{H^{s+2}})^2$.
\end{lemma}

\begin{proof}
The nondivergence form is
\[
 h_{tt}+\lambda t^n(-h_t)^{n+2}
                 \det\nolimits_{g_S}(\nabla_S^2 h+h g_S)=0 .
\]
Set $a=\lambda(-H')^{n+2}H^{d-1}$ and
$b_0=-(n+2)\lambda(-H')^{n+1}H^d$. The negative linearization in
degree $l$ is the ordinary differential operator
\[
 \mathcal L_l=-\partial_{tt}-t^n b_0(t)\partial_t
                       +a(t)t^n(L_l-d).
\]
On a short reference interval $a\ge a_*>0$ and $|b_0|\le C$.

Consider first $v'_l(0)=v_l(T)=0$. For $N=l\ge2$ choose
\[
 B_N(t)=N^{-2\alpha}b_*(N^\alpha t),\qquad
 b_*(z)=(1+\varepsilon z^2)^{-n/2}.
\]
The second derivative contribution to $\mathcal L_l B_N$ is
$n\varepsilon(1-(n+1)\varepsilon z^2)(1+\varepsilon z^2)^{-n/2-2}$,
and the potential contribution is at least $c_na_*z^n b_*(z)$
since $L_l-d\ge c_n N^2$ and $\alpha(n+2)=2$. If
$\varepsilon z^2\le 1/(2(n+1))$ the first term is at least
$c_n\varepsilon$. On the complement the first is at least
$-C_n\varepsilon$ and $z^n b_*(z)\ge c_n\varepsilon^{-n/2}$.
Choose $\varepsilon$ small, then $T$ small to absorb the drift using
$|B_N'|\le C_n\sqrt{\varepsilon}$. We obtain
$\mathcal L_l B_N\ge c>0$, $B'_N(0)=0$, $B_N(T)>0$
uniformly in $N$. The scalar maximum principle, with even reflection at
zero and odd extension of the drift, bounds a homogeneous-data solution to
$\mathcal L_l v_l=f_l$ by $C B_N(t)\sup_t|f_l(t)|$. Existence follows
by shooting since the homogeneous kernel is zero. For a degree block,
apply this estimate to its inner product with each unit vector of the
real harmonic space; this gives the same constant for the block norm
$\|\cdot\|_2$, independently of multiplicity. In particular
\[
 N^{2\alpha}\|v_l(0)\|_2+
  \sup_t N^2 t^n\|v_l(t)\|_2
                \le C\sup_t\|f_l(t)\|_2 .
\]
Integrate the first-order equation for $v'_l$ with an integrating
factor, using the potential estimate and $v'_l(0)=0$; this bounds
$\sup_t\|v_l'\|_2$, then the equation bounds $\sup_t\|v_l''\|_2$.
For $l=0,1$, the mixed inverse of $-\partial_{tt}$ satisfies
$\|v'\|_\infty\le T\|v''\|_\infty$ and
$\|v\|_\infty\le T^2\|v''\|_\infty$. The remaining terms have
relative norm $O_n(T^{n+1}+T^{n+2})$ and are absorbed by a Neumann
series. Summation shows that the zero-data inverse $\mathcal S$ maps
$Y_s$ boundedly into $X_s$ and its trace at zero into $H^{s+2\alpha}$.

Take $\chi\in C^\infty([0,\infty))$, equal to one near zero and
supported in $[0,1/2]$. Write $g_l=\Pi_l g$, $b_l=\Pi_l b$.
Lift the two data using
\[
 E_l(t)=t\chi(\langle l\rangle^\alpha t/T)g_l+
        \chi(\langle l\rangle(T-t)/T)b_l .
\]
On the first support, $t\le T/(2\langle l\rangle^\alpha)$, so
two time derivatives or multiplication by $\langle l\rangle^2t^n$
cost at most $C_T\langle l\rangle^\alpha\|g_l\|_2$, using
$2-(n+1)\alpha=\alpha$. On the second support the cost is
$C_T\langle l\rangle^2\|b_l\|_2$. The lower derivatives obey
the same bounds. Thus $E\in X_s$, $E(0)=0$, and
$v_1=E-\mathcal S\mathcal L E$ is the bounded linear solution.

We detail the estimate for the angular determinant. For an integer
$m\ge1$, $s\ge0$, $\gamma>d/2+1$, and scalar factors $F_i$, one has
\begin{equation}\label{eq:weighted-product-nd}
 \left\|t^n\prod_{i=1}^m F_i\right\|_{Y_s}
 \le C_{m,s,\gamma}
       \sum_{i=1}^m \|t^n F_i\|_{Y_s}
                          \prod_{j\ne i}\|F_j\|_{Y_\gamma}.
\end{equation}
For finite expansions, split each product term by its highest frequency
$N$, breaking ties by the order of the factors, and attach the weight
$t^n$ to that factor. If the remaining degrees are $j_1,\dots,j_{m-1}$,
set $J=\sum j_i$. Output degree $l$ must satisfy $|l-N|\le J$ and
$l\le mN$. For the upper bound use the degree of the product polynomial;
for the lower bound test the $N$-block against the product of an
$l$-harmonic and the remaining polynomials: orthogonality gives zero
if $l+J<N$. The addition formula gives
$\|\Pi_j F\|_\infty\le C_d\langle j\rangle^{(d-1)/2}
\|\Pi_j F\|_2$ (the harmonic multiplicity is
$O_d(\langle j\rangle^{d-1})$). For the fixed low degrees use
$\langle l\rangle^s\le C_{m,s}\langle N\rangle^s$ and take the
$\ell^2_l$ norm after summing in $N$. Convolution by
$\mathbf1_{[-J,J]}$ has norm at most $2J+1$, also when the output
degree is small. Finally $2J+1\le C_m\prod_i\langle j_i\rangle$,
and each low sum is bounded by Cauchy--Schwarz since
$\gamma>(d-1)/2+1+1/2$. This proves the estimate, extended to
the stated spaces by truncation. The same proof works without $t^n$.

To apply \eqref{eq:weighted-product-nd}, represent tangent tensors
by ambient Euclidean components. With $P_\omega=I-\omega\omega^{\mathsf T}$,
the differentiations $(P_\omega e_i)\cdot\nabla_S$ are linear
combinations of the rotation fields
$\omega_j\partial_i-\omega_i\partial_j$ with polynomial coefficients
in $\omega$. Tangential projection of the differentiated spherical
gradient therefore expresses each ambient component of $\nabla_S^2 v$
as a finite sum of compositions of at most two rotation fields acting on
$v$, multiplied by fixed polynomial coefficients. Each rotation preserves degree and costs at most
$C\langle l\rangle$ on its $l$-block, by the rotation sum-of-squares
identity for $-\Delta_S$. Multiplication by a fixed polynomial of degree
$D$ shifts block degrees by at most $D$ by the same orthogonality argument.
The ambient curvature matrix $Q_v=\nabla_S^2 v+vP_\omega$ thus satisfies
componentwise
\[
 \|Q_v\|_{Y_{s-2}}+\|t^n Q_v\|_{Y_s}\le C\|v\|_{X_s}.
\]
The angular determinant is
$\det_{\mathbb R^n}(Q_h+\omega\omega^{\mathsf T})$.
All nonlinear terms of the negative equation at $H+v$, after subtracting
$\mathcal L v$, are $t^n$ times products with at least two factors from
$v_t,Q_v$, multiplied by smooth reference coefficients polynomial in
$\omega$. Take $\gamma=s-2>d/2+1$ and apply
\eqref{eq:weighted-product-nd} to each term. The resulting polynomial
$\mathcal R:X_s\to Y_s$ has norm $O(\|v\|_{X_s}^2)$ near zero.
This placement of the sole weight on the highest angular frequency
controls terms with several angular Hessians.

Write $v=E+w$ with homogeneous mixed data for $w$. The analytic
implicit function theorem and the mixed inverse give a unique small
solution of $\mathcal L(E+w)+\mathcal R(E+w)=0$, analytic in the
two data in $X_s$. The identity $v=v_1-\mathcal S\mathcal R(v)$
gives the stronger analytic trace and both quadratic estimates.
\end{proof}

\section{The Neumann-to-boundary multipliers at the ball}
The Eulerian linearized equation on the ball is
$L_U w=\cof(D^2U):D^2w+n\lambda(-U)^{n-1}w=0$.
The cofactors in the radial and tangential directions are
$(U'/r)^{n-1}$ and $U''(U'/r)^{n-2}$. In a spherical harmonic of
degree $\ell$, multiplication by $r^{n-1}$ yields the equation
\begin{equation}\label{eq:sphericalode}
 (p y')'=(L_\ell b-c)y,\qquad
 p=(U')^{n-1},\quad b=U''(U')^{n-2}/r,\quad
 c=n\lambda r^{n-1}(-U)^{n-1}.
\end{equation}
Here $p,b,c$ are used only in the radial equation. A regular solution
is the branch at $r=0$ compatible with smoothness at the center.

\begin{lemma}\label{lem:modes}
The regular modes of degrees zero and one are multiples of $U$ and
$U'$, respectively. In degree $\ell\ge2$ there is a unique regular
solution $y_\ell(1)=1$. It is positive on $(0,1]$ and its slope
$m_\ell=y_\ell'(1)$ satisfies $1=m_2<m_3<m_4<\cdots$ and
$m_\ell\asymp_n\ell^\alpha$.
\end{lemma}
\begin{proof}
The reference solutions in degree zero and one come from multiplying
the potential and translating its argument. In degree two use
$\psi=rU'$, from the volume-preserving deformations
$U(|\exp(tS)x|)$ with $S$ symmetric and trace free.
It satisfies $\psi(1)=\psi'(1)=1$.
For completeness, $U'(r)=\gamma r+O(r^3)$, $\gamma>0$, so
$p'/p=(n-1)/r+O(r)$, $b/p=r^{-2}+O(1)$ and $c/p=O(1)$ near zero.
Setting $y=r^\ell V$ gives
\[
 (r^{2\ell+n-1}V')'=r^{2\ell+n-1}(F_\ell V+G V'),\qquad
 F_\ell=O_\ell(1),\quad G=O(r).
\]
Integrate the right side from zero, divide by $r^{2\ell+n-1}$,
then integrate once more, imposing $V(0)=1$. This is a contraction
on continuous pairs $(V,V')$ on a sufficiently short interval:
the first integration after division costs $O_\ell(r)$, the next
another $O(r)$. Thus $V=1+O_\ell(r^2)$, $V'=O_\ell(r)$, and the
solution continues to the regular endpoint $1$. For $\ell\ge2$ the
resulting $yY_\ell$ and its gradient are bounded near zero. Integrating
by parts off a ball of radius $\delta$ and sending $\delta$ to zero
removes the point in the weak equation; interior ellipticity then makes
the solution smooth there. Two regular solutions
have constant Wronskian times $p$, vanishing at zero, so are proportional.
In particular this branch accounts for all coefficients of a smooth
solution. For $\ell>2$ put $z=y/\psi$. Then
\[
 (p\psi^2z')'=(L_\ell-L_2)b\psi^2z.
\]
The branch just constructed starts with $z>0$, $z'>0$ and stays
positive and increasing by integration. Normalize at $1$. Subtraction
of the equations for two normalized solutions gives, for $\ell>j\ge2$,
\[
 m_\ell-m_j=(L_\ell-L_j)\int_0^1 b y_\ell y_j\,dr>0.
\]

Write $D=L_\ell-L_2$, $a_0=p\psi^2$ and $b_0=b\psi^2$. Integration
against $z=y_\ell/\psi$ identifies $m_\ell-1$ with
$\int_0^1(a_0|z'|^2+D b_0|z|^2)\,dr$. This energy is minimal among
smooth bounded competitors with trace $1$ at $r=1$, by expanding the
square about $z$ and integrating the cross term. The origin term
vanishes since $a_0z'\to0$. On a fixed outer collar $a_0\asymp1$ and
$b_0\asymp(1-r)^n$. Take $\delta=D^{-1/(n+2)}$. A cutoff of width
$\delta$ and trace $1$ has energy at most $C/\delta$ for large $\ell$.
Conversely restricting the energy to $[1-\delta,1]$ and rescaling
gives a lower bound of $c/\delta$ times
$\int_0^1(|Z'|^2+t^n|Z|^2)\,dt$ with $Z(0)=1$. This integral has a
positive lower bound: either $\|Z'\|_2\ge1/2$, or $|Z|\ge1/2$
throughout. As $D\asymp\ell^2$, this proves the claimed order.
\end{proof}

\section{Matching the collar to the core}\label{sec:match}
Write $S=\mathbb S^{n-1}$, with its standard area measure $d\theta$.
Choose $0<T_1<T$ with $T$ as in Lemma~\ref{lem:collar}, and set
$R=H(T_1)$ and $r_*=H(T)<R$. The collar has unknown inner support
$r_*+b$ and outer derivative $-1+g$. The core is the fixed ball
$B_R$ with unknown Dirichlet data $-T_1+a(x/R)$. We take
\[
 a\in X=C^{3,1/2}(S),\qquad b\in Z=H^{s+2}(S),\qquad g\in H^k(S).
\]
The reference data are $a=b=g=0$. The positive separation $R-r_*$
will give a compact linear matching operator in these unequal trace spaces.

On the closed core the nonlinear Dirichlet map
\[
 v\longmapsto\big(\det D^2v-\lambda(-v)^n,\ v|_{\partial B_R}\big)
\]
maps $C^{3,1/2}$ analytically into $C^{1,1/2}\times C^{3,1/2}$.
Its interior derivative at $U$ is
\[
 L_Uw=(\operatorname{cof}D^2U):D^2w+n\lambda(-U)^{n-1}w.
\]
It is uniformly elliptic on $\overline B_R$. Homogeneity gives
$L_U(-U)=0$ and $-U\ge T_1$ there. Writing $w=(-U)v$ removes
the zeroth-order term. The classical Schauder Dirichlet theorem on
the ball \cite[Chapter~6]{GT} gives an inverse with the indicated norms, including the
$C^{3,1/2}$ estimate with $C^{1,1/2}$ forcing.
The implicit function theorem gives an analytic core solution $u_a$
close to $U$ with positive definite Hessian. Let $h=h(g,b)$ be the
solution of the collar equation. Since $s>d/2+5$, its smallness and
Sobolev embedding preserve $h>0$, $h_t<0$ and
$Q(h)=\nabla_S^2 h+hI>0$ on the closed collar. The normal parametrization
$x(t,\theta)=h\theta+\nabla_S h$ gives nested strictly convex levels.
The physical potential $u_c(x(t,\theta))=-t$ has gradient
$p\theta$, $p=-1/h_t$. Its tangential Hessian at each level is
$p Q(h)^{-1}$. The positive determinant $\lambda t^n$ therefore
gives a positive definite full Hessian for $t>0$.

Define the two measurements
\[
 C(a)=h_{\{u_a\le -T\}}-r_*,\qquad
 D(g,b)(\omega)=u_c(R\omega)+T_1.
\]
Both measured interfaces stay in the interior of the corresponding
solution regions. Indeed the perturbed core level lies about the sphere
of radius $r_*$, and the collar preimage of $\partial B_R$ lies about
$t=T_1$. After shrinking the data neighborhoods, both separations
are bounded below by fixed positive constants.

\begin{lemma}\label{lem:interfacereg}
The measurements $C:X\to Z$ and $D:H^k(S)\times Z\to X$ are $C^2$
near the reference data. Their first derivatives are compact operators.
\end{lemma}
\begin{proof}
On smaller interior sets about the measurements, both equations are
uniformly elliptic. For the collar, the principal coefficients in
orthonormal spherical coordinates are $1$ in the $t$ direction and
$\lambda t^n(-h_t)^{n+2}\operatorname{cof}Q(h)$ in the angular
directions. The collar norm controls $h,h_t,h_{tt}$ uniformly in
angular $H^s$. The equation for $h_{tt}$ bounds $h_{ttt}$ on a
fixed interior cylinder by differentiation in $t$.
Thus $h$ has a uniform starting $C^{2,1/2}$ bound there. On the
core this bound follows from its solution norm. Interior difference
quotients and Schauder estimates, applied on successively smaller
sets, bound every prescribed finite spatial derivative of both
solutions uniformly. For example, the first difference quotients obey
linear equations whose averaged principal coefficients are uniformly
elliptic and bounded in $C^{0,1/2}$. The sphere is covered by finitely
many smooth charts; lower-order chart coefficients obey the same bounds.

Write $w(p)=u_a$ for $p=a\in E=X$, or $w(p)=h(g,b)$ for
$p=(g,b)\in E=H^k(S)\times Z$. Work in the corresponding fixed physical
or level coordinates. Fix smooth neighborhoods $V\Subset V'$ of the
measurement surface, with $\overline{V'}$ in the elliptic interior.
Write $W_r(p)=D_p^r w(p)$ for $0\le r\le3$, where $W_0=w$.
Analyticity in the original solution norm bounds the operator norms of
these variations on a sufficiently small data ball. For every integer
$j\ge0$, on the same ball,
\[
 \|W_r(p)[e_1,\ldots,e_r]\|_{C^{j+1}(\overline V)}
 \le C_{j,V,V'}\prod_{i=1}^r\|e_i\|_E,\qquad r=1,2,3 .
\]
Indeed, the first variation solves the homogeneous linearized equation.
At order two the forcing is bilinear in the first variations and their
spatial derivatives through order two. At order three it consists of
trilinear terms in first variations and bilinear terms in first and
second variations, again with at most two spatial derivatives per
factor. The coefficients have uniform interior bounds by the preceding
bootstrap. At each order the original solution norm gives a $C^0$
bound. Interior Schauder estimates on nested sets between $V$ and $V'$
then give the displayed estimate by induction, with constants independent
of $p$ and of all the directions.

To see that these are derivatives in the stronger topology, let
$\|\cdot\|_{r,j}$ be the operator norm of an $r$-linear map
$E^r\to C^j(\overline V)$, with the usual function norm for $r=0$.
For a segment $p+\tau v$ in the data ball, the integral Taylor formula
in the original solution norm gives
\[
 \begin{aligned}
 \|W_r(p+v)-W_r(p)-W_{r+1}(p)[v,\cdot]\|_{r,j}
       &\le C\|v\|_E^2 &&(r=0,1),\\
 \|W_2(p+v)-W_2(p)\|_{2,j}&\le C\|v\|_E .
 \end{aligned}
\]
For the first line integrate $(1-\tau)W_{r+2}(p+\tau v)[v,v,\cdot]$;
for the second integrate $W_3(p+\tau v)[v,\cdot]$. With the remaining
directions fixed in the unit ball, the Riemann sums have the asserted
bounds in $C^{j+1}(\overline V)$. Compactness in $C^j(\overline V)$
and convergence in the original norm identify their limit and preserve
the bounds. Taking the supremum over the directions gives the stated
operator norms. This proves $C^2$ dependence into $C^j(\overline V)$.

For $C(a)$ the supporting point near $x=r_*\theta$ solves
$u_a(x)=-T$ and $(I-\theta\otimes\theta)Du_a(x)=0$.
In the normal and tangent frames its pointwise Jacobian at the
reference is diagonal with entries $U'(r_*)$ and $U'(r_*)/r_*$
(the latter in all tangent directions). For $D(g,b)$ solve
$x(t,\theta)=R\omega$; its Jacobian has absolute determinant
$|h_t|\det Q(h)$ in an orthonormal frame. Each system is locally
invertible uniformly in the angular variable, and the unique local
solutions agree on overlapping charts. For any fixed integer $j$
these pointwise implicit operations are $C^2$ into $C^j(S)$: use the
implicit function theorem on $C^j$ functions in local charts and
the higher interior bounds just proved, using three extra spatial
derivatives for the composed coefficients and their data variations.
Multiplication by the inverse Jacobian is bounded in $C^j$.
The outputs are $x\cdot\theta-r_*$ and $-t+T_1$, respectively.
Taking $j>k+5$ gives compact embedding into both requested trace spaces.
\end{proof}

The matching equations $a=D(g,b)$, $b=C(a)$ enforce equality of
the two physical potentials on $\partial B_R$ and on their common
level $-T$. They also enforce equality on the intervening annulus.
Indeed their difference obeys $\mathcal Lw=A^{ij}w_{ij}+cw=0$
with coefficients averaged along the segment of the two potentials
and their Hessians. Set $\zeta=-U-\sigma$ with a small fixed
$\sigma>0$. On a closed band containing the reference annulus,
$\zeta>0$ and $L_U\zeta=-\sigma n\lambda(-U)^{n-1}<0$ uniformly.
The core and collar are $C^2$ close to $U$ up to the two boundaries
of the varying overlap by their solution norms and the uniformly
invertible physical level coordinates there. Hence
$\mathcal L\zeta<0$ and $\mathcal L$ is uniformly elliptic on this
overlap. The maximum principle for $w/\zeta$ gives $w=0$. The same
argument applies to $L_U$ in the reference annulus.

Let $J_1 f=(n/|S|)\int_S f(\theta)\theta\,d\theta$ be the vector
of first harmonic coefficients. For positive $\rho$ near $1$ in
$H^k(S)$ introduce $\beta\in\mathbb R^n$ and define
\[
 \rho_\beta=(\rho^{\,n+1}+\beta\cdot\theta)^{1/(n+1)},\qquad
 g_\beta=1-1/\rho_\beta,\qquad
 G(a,b,\beta;\rho)=
  \big(a-D(g_\beta,b),\ b-C(a),\ J_1 b\big).
\]
The derivative of $G$ in $(a,b,\beta)$ at $(0,0,0;1)$ is the
identity plus a compact operator on $X\times Z\times\mathbb R^n$
by Lemma~\ref{lem:interfacereg}; the extra row and column change
the identity by finite rank. In particular it has Fredholm index zero.

To test its kernel, denote the collar support variation by $v$.
The physical variation there is $w(r,\theta)=-U'(r)v(t,\theta)$
at $r=H(t)$, by differentiating the level equation. Hence
$w_r=-U''v+(U')^2v_t$. The linear matching equations identify the
two physical variations on the overlap boundary: on $\partial B_R$
both traces are $\delta a$, and on $\partial B_{r_*}$ both equal
$-U'(r_*)\delta b$. Their difference solves $L_Uw=0$ on the annulus,
so they coincide there. The glued variation is regular at the center,
solves $L_Uw=0$ in $B_1$, and has traces
\[
 w(1,\theta)=-v(0,\theta),\qquad
 w_r(1,\theta)=\delta\beta\cdot\theta/(n+1).
\]
Here $U'(1)=1$ and $U''(1)=0$. Apply Green's identity to this
variation and the translation solution $\partial_i U$ on $B_r$,
then let $r\uparrow1$. The cofactor matrix has divergence-free rows,
its radial eigenvalue is $(U'(r)/r)^{n-1}$, and
$\partial_i U=U'(r)\theta_i$. The traces of $w,w_r$ are continuous
by the collar estimates. The limit gives
$0=\int_S\theta_i w_r(1,\theta)\,d\theta
=|S|\delta\beta_i/[n(n+1)]$. Thus $\delta\beta=0$.

By Lemma~\ref{lem:modes} every regular degree $\ell\ge2$ radial mode
is a multiple of the solution with boundary value $1$ and nonzero
boundary derivative $m_\ell$. The homogeneous radial derivative
kills all these modes. It also kills the regular radial mode $U$.
The remaining modes are translations $w=-U'(r)v_0\cdot\theta$ for
some $v_0\in\mathbb R^n$. Thus $\delta b=v_0\cdot\theta$ and the row
$J_1\delta b=0$ forces $v_0=0$. Both interface traces vanish.
The derivative is injective, hence invertible. The implicit function
theorem now supplies a $C^2$ branch of matched solutions for every
$\rho$ in an open $H^k$ neighborhood of $1$.

The common physical potential $u$ is strictly convex on its open
convex outer domain $\Omega$, with zero trace and continuous gradient
up to the boundary. In outer normal parameters its boundary gradient
is $\rho_\beta(\theta)\theta$, which parametrizes the positively
oriented boundary of $P_\beta=\{r\theta:0\le r<\rho_\beta(\theta)\}$.
Indeed the map from normal parameter to source boundary preserves
orientation since $Q(h)>0$; the radial parametrization of the
target has outer orientation. The degree of $Du$ off that target
boundary is consequently one inside $P_\beta$ and zero outside its
closure. All interior preimages have positive Jacobian. Openness of
the interior gradient map also excludes an interior preimage of a
target boundary point. Thus $Du(\Omega)=P_\beta$. Change of variables
and the zero boundary trace yield
\[
 \frac1{n+1}\int_S(\rho^{\,n+1}+\beta\cdot\theta)\theta\,d\theta
 =\int_{P_\beta}y\,dy
 =-\frac{\lambda}{n+1}\int_\Omega D((-u)^{n+1})\,dx=0 .
\]
It follows that $\beta=-J_1(\rho^{\,n+1})$. In particular $\beta=0$
on the submanifold of centered targets.

Finally translate $\Omega$ by minus its centroid $c$. For its outer
support $h_o=h(0,\cdot)$ put $x_o=h_o\theta+\nabla_S h_o$.
The divergence theorem gives
\[
 |\Omega|=\frac1n\int_S h_o\det Q(h_o)\,d\theta,\qquad
 c=\frac1{(n+1)|\Omega|}\int_S x_o h_o\det Q(h_o)\,d\theta .
\]
These are smooth functionals of $h_o\in H^{k+\alpha}$. The translated
support is $h_o-c\cdot\theta$. Translation preserves the gradient
image, so reconstruction uniqueness identifies the result with
$h_{T_\lambda(P)}$ when $\rho=\rho_P$ is centered. On the ambient
$H^k$ neighborhood the same formula gives its $C^2$ extension.

At the reference, $Dc[f]=(1/|B_1|)\int_S f(\theta)\theta\,d\theta
=J_1 f$, by differentiating the volume moment with normal boundary
velocity $f$. Thus centering removes the first harmonic of the
output to first order. For input variation $g_0=\delta\rho$,
the preceding formula for $\beta$ gives
$w_r(1)=g_0-(J_1g_0)\cdot\theta$. The mean part of $w$ is a
multiple of $U$, hence has zero boundary trace. In degree $\ell\ge2$
the solution with assigned derivative $g_{0,\ell}$ has boundary
trace $g_{0,\ell}/m_\ell$. As the support variation is $-w(1)$,
the derivative $M$ of the centered map has symbol $0$ in degrees
zero and one and $-1/m_\ell$ in every degree $\ell\ge2$.
Ordinary Taylor expansion of this $C^2$ extension yields
\[
 \|h_{T_\lambda(P)}-1-M(\rho_P-1)\|_{H^{k+\alpha}}
 \le C\|\rho_P-1\|_{H^k}^2 .
\]

\section{Changing boundary coordinates}
\label{sec:nd-chart}
We use the spectral Sobolev norms on $\mathbb S^{d}$, $d=n-1$, and write
$\alpha=2/(n+2)$. In these norms a real spherical harmonic multiplier
has operator norm equal to the supremum of its symbol. Put
$s_0=k+\alpha-1>d/2+1$.

\begin{lemma}\label{lem:nd-chart}
Let $h=1+f$ be a support function and $e=\|f\|_{H^{k+\alpha}}$
sufficiently small. The radial function of the same body satisfies
\[
 \|\rho-1\|_{H^{k+\alpha}}\le C e,\qquad
 \|\rho-h\|_{H^k}\le C e^{1+\alpha}.
\]
\end{lemma}
\begin{proof}
For normal $\nu\in\mathbb S^d$ write
\[
  X(\nu)=h(\nu)\nu+\nabla_S h(\nu),\qquad
  R=|X|,\qquad \Phi=X/R,\qquad \Psi=\Phi^{-1}.
\]
Here $h>0$ and $\nabla_S^2h+hI$ is positive definite by Sobolev
embedding. The radial direction $\Phi$ is $C^1$ close to the identity
and is a diffeomorphism. In ambient components,
$\Phi-\mathrm{id}=O(e)$ in $H^{s_0}$, by the algebra property and
smooth functions of $X$ near the sphere.
The composition and inversion theorem for Sobolev diffeomorphisms,
including fractional indices \cite[Theorem~B.2]{IKT}, gives a uniform
bound for pullback on $H^{s_0}$ for diffeomorphisms in an
$H^{s_0}$ neighborhood of the identity. Indeed pullback is continuous
jointly in the function and the diffeomorphism and linear in the
function, giving a uniform operator bound on a sufficiently small
neighborhood. Continuity of inversion puts $\Psi$ in this neighborhood
and $\Psi-\mathrm{id}=-(\Phi-\mathrm{id})\circ\Psi$ gives
$\|\Psi-\mathrm{id}\|_{H^{s_0}}\le Ce$.

We first have $\rho=R\circ\Psi$ and
$\|\rho-1\|_{H^{s_0}}\le Ce$. Differentiating the physical boundary
point $\rho(\omega)\omega$ in a tangent direction and pairing with its
normal $\Psi(\omega)$ gives
\[
 \nabla_S\rho(\omega)
 =-\rho(\omega)\,
 \frac{\Psi(\omega)-(\Psi(\omega)\cdot\omega)\omega}
      {\Psi(\omega)\cdot\omega}.
\]
The denominator stays positive and the numerator is $O(e)$ in
$H^{s_0}$. The gradient identity therefore bounds
$\rho-1$ in $H^{s_0+1}$ by $Ce$.

Next $R-h=|\nabla_Sh|^2/(R+h)$ is $O(e^2)$ in $H^{s_0}$. Join
$\omega$ to $\Psi(\omega)$ by
$\Psi_\tau(\omega)=((1-\tau)\omega+\tau\Psi(\omega))/
|(1-\tau)\omega+\tau\Psi(\omega)|$. All these maps are in the same
Sobolev diffeomorphism neighborhood, and
$\|\partial_\tau\Psi_\tau\|_{H^{s_0}}\le Ce$ uniformly for
$0\le\tau\le1$. The identity
\[
 h\circ\Psi-h=\int_0^1(\nabla_S h\circ\Psi_\tau)
                         \cdot\partial_\tau\Psi_\tau\,d\tau
\]
and the composition bound yield $\|h\circ\Psi-h\|_{H^{s_0}}\le Ce^2$.
Consequently $\rho-h=(R-h)\circ\Psi+h\circ\Psi-h$ is $O(e^2)$ in
$H^{s_0}$ and $O(e)$ in $H^{s_0+1}$. Since
$k=\alpha s_0+(1-\alpha)(s_0+1)$, interpolation proves the second
estimate.
\end{proof}

\section{Iteration and limits of the two parity subsequences}
\label{sec:nd-dynamics}
For a centered body $K$ let $|K|$ denote volume. Define
\[
  G(K)=\frac1{|K|}\int_K xx^{\mathsf T}\,dx,\qquad
  c(K)=\left(\frac{|B|}{|K|}\right)^{1/n},\qquad
  S(K)=(\det G(K))^{1/(2n)}G(K)^{-1/2}.
\]
The body $\mathcal N K=c(K)S(K)K$ has volume $|B|$ and scalar
covariance, and $\det S(K)=1$. If $K=\mathcal N K$ and
$v=\rho_K-1$, polar integration gives, with sphere measure,
\[
 \int ((1+v)^n-1)=0,\qquad \int(1+v)^{n+1}\omega=0,\qquad
 \int(1+v)^{n+2}(\omega\omega^{\mathsf T}-I/n)=0 .
\]
The linear parts test precisely degrees zero, one and two. The
remaining terms have size at most $C\|v\|_{H^k}^2$ near zero, so
$\|\Pi_{\le2}v\|_{H^k}\le C\|v\|_{H^k}^2$. For a general centered
$Y$ near $B$ with $w=\rho_Y-1$, the same moment formulas give
\begin{equation}\label{eq:nd-balance}
 |c(Y)-1|+\|S(Y)-I\|
 \le C\big(\|\Pi_{\le2}w\|_{H^k}+\|w\|_{H^k}^2\big).
\end{equation}
Indeed the volume change at first order sees only the mean of $w$,
and the derivative of the smooth matrix function defining $S$ at
$G(B)=I/(n+2)$ sees only the trace-free covariance variation.

Set $K=\mathcal N K$, $\eta=\|\rho_K-1\|_{H^k}$ and $Y=T_\lambda(K)$.
Theorem~\ref{thm:map} bounds $h_Y-1-Mv$ by $C\eta^2$ in
$H^{k+\alpha}$. Adding the change of coordinates $\rho_Y-h_Y$ from
Lemma~\ref{lem:nd-chart} gives
\[
 \|\rho_Y-1-Mv\|_{H^k}\le C\eta^{1+\alpha},\qquad
 \|\rho_Y-1\|_{H^{k+\alpha}}\le C\eta .
\]
In degrees at least three the multiplier norm is $1/m_3$; in lower
degrees $Mv=O(\eta^2)$. Hence
$\|w\|_{H^k}\le m_3^{-1}\eta+C\eta^{1+\alpha}$, and the right side
of \eqref{eq:nd-balance} is $O(\eta^{1+\alpha})$.

For matrices $D$ near $I$ put $\delta=\|D-I\|$ and
$\Theta_D(\omega)=D^{-1}\omega/|D^{-1}\omega|$. The radial action is
\[
  \rho_{DY}(\omega)=|D^{-1}\omega|^{-1}\rho_Y(\Theta_D(\omega)).
\]
The difference $z\mapsto z\circ\Theta_D-z$ is uniformly bounded
$H^k\to H^k$. As a map $H^{k+1}\to H^k$ its norm is at most
$C\delta$, by integrating along $D_\tau=I+\tau(D-I)$: the derivative
$\partial_\tau\Theta_{D_\tau}$ has all its required smooth norms
$O(\delta)$. Interpolation gives an $H^{k+\alpha}\to H^k$ norm
at most $C\delta^\alpha$. The smooth scalar prefactor differs from
one by $O(\delta)$ in $C^{k+1}$. Taking $D=c(Y)S(Y)$ thus gives
\[
 \|\rho_{\mathcal N Y}-\rho_Y\|_{H^k}
 \le C(\delta+\delta^\alpha\eta)
 \le C\eta^{1+\alpha},
\]
because $\delta=O(\eta^{1+\alpha})$ and
$1+\alpha(1+\alpha)>1+\alpha$. Put $a=1/m_3$ and fix
$q=(1+a)/2$. On a sufficiently small neighborhood we have
\[
 \|\rho_{\mathcal N T_\lambda(K)}-1\|_{H^k}
 \le a\eta+C\eta^{1+\alpha}\le q\eta .
\]

\begin{proof}[Proof of Theorem~\ref{thm:orbit}]
Let $\iota(A)=A^{-\mathsf T}$. For every $A\in SL(n,\mathbb R)$
and $b>0$, the change $u(x)\mapsto b\,u(A^{\mathsf T}x)$ gives
$T_\lambda(bAP)=\iota(A)T_\lambda(P)$ by reconstruction uniqueness.
Starting from $K_0=\mathcal NP_0$, set $Y_j=T_\lambda(K_j)$,
$K_{j+1}=\mathcal N Y_j$ and $e_j=\|\rho_{K_j}-1\|_{H^k}$.
The smooth matrix action above gives
$e_0\le C\|\rho_{P_0}-1\|_{H^k}$, using the bounded $H^k$ pullback
for the initial radius and \eqref{eq:nd-balance}. Consequently
$e_j\le q^j e_0$ and $\sum_{r\ge0}e_r^\alpha\le
e_0^\alpha/(1-q^\alpha)$. Applying
$e_{r+1}\le a e_r(1+(C/a)e_r^\alpha)$ successively now gives
\begin{equation}\label{eq:endpoint-product}
 e_j\le a^j e_0\prod_{r<j}\bigl(1+(C/a)e_r^\alpha\bigr)
     \le a^j e_0\exp\!\left(\frac{C e_0^\alpha}{a(1-q^\alpha)}\right)
     \le C_{n,k}a^j e_0 .
\end{equation}
The last constant is uniform on the chosen neighborhood, including
$e_0=0$. Represent the original iterates as
$P_j=b_j A_j K_j$ with
$b_0=c(P_0)^{-1}$ and $A_0=S(P_0)^{-1}$. Equivariance gives
\[
 b_{j+1}=c(Y_j)^{-1},\qquad A_{j+1}=\iota(A_j)S(Y_j)^{-1}.
\]
The involution $\iota$ is a group homomorphism. Hence
$H_j=\iota^j(A_j)$ satisfies
$H_{j+1}=H_j\iota^{j+1}(S(Y_j)^{-1})$; by \eqref{eq:nd-balance}
each right factor differs from $I$ by at most $Ce_j^{1+\alpha}$.
Submultiplicativity bounds the partial products by a constant times
$\exp(C\sum_r e_r^{1+\alpha})$. Summing their successive differences
gives $H_j\to A\in SL(n,\mathbb R)$ and, by \eqref{eq:endpoint-product},
\[
 \|A-H_j\|\le C\sum_{r\ge j}e_r^{1+\alpha}
      \le C a^{j(1+\alpha)}e_0^{1+\alpha}.
\]
For $j\ge1$, $|b_j-1|\le Ce_{j-1}^{1+\alpha}\le C a^j e_0$,
since $a^{(j-1)(1+\alpha)}\le a^{-1}a^j$ and $e_0$ is small.
For $j=0$ the scale error is bounded by $C\|\rho_{P_0}-1\|_{H^k}$.
Inversion and transpose are Lipschitz on the fixed matrix neighborhood,
so the same matrix tail bound holds for $A_j-\iota^j(A)$. The radial
action formula at these uniformly bounded near-identity matrices
controls the contribution of $\rho_{K_j}-1$ by $Ce_j$.
The radial function of a linear image of the ball depends smoothly
on its matrix, so
\[
 \|\rho_{P_j}-\rho_{\iota^j(A)B}\|_{H^k}
 \le C_{n,k}a^j\|\rho_{P_0}-1\|_{H^k}.
\]
A two-periodic orbit equals its two respective limits. Conversely
$(AB,\iota(A)B)$ is an exact orbit by equivariance and
$T_\lambda(B)=B$.
\end{proof}

\paragraph*{Sharpness of the geometric rate}
Fix a real degree-three harmonic $Y$ of unit $H^k$ norm. Take
$P_0=K_0$ with radial function $1+v_0$, where $v_0=\varepsilon Y+b(\varepsilon)$
and $b\in\bigoplus_{\ell=0}^2\operatorname{ran}\Pi_\ell$.
Impose the three normalization conditions above by setting
$\Pi_0((1+v_0)^n-1)$, $\Pi_1(1+v_0)^{n+1}$ and $\Pi_2(1+v_0)^{n+2}$
equal to zero. At the ball the derivative in $b$ has diagonal blocks
$nI,(n+1)I,(n+2)I$, and the derivative in $\varepsilon$ vanishes by
orthogonality. The finite-dimensional implicit function theorem gives
$b(\varepsilon)=O(\varepsilon^2)$, so the graph is smooth, strictly convex
for small $|\varepsilon|$, centered and exactly normalized. In particular
$\Pi_3v_0=\varepsilon Y$ and $e_0\asymp|\varepsilon|$.

For $v_j=\rho_{K_j}-1$, the support estimate, radial chart estimate and
normalization estimate used above give $\Pi_3v_{j+1}=-a\Pi_3v_j+r_j$
with $\|r_j\|_{H^k}\le Ce_j^{1+\alpha}$. Setting $z_j=(-a)^{-j}\Pi_3v_j$,
the endpoint bound \eqref{eq:endpoint-product} gives
\[
 \sum_{j\ge0}\|z_{j+1}-z_j\|_{H^k}
 \le Ca^{-1}e_0^{1+\alpha}\sum_{j\ge0}a^{\alpha j}.
\]
Thus $z_j$ converges and stays within $C|\varepsilon|^{1+\alpha}$ of
$\varepsilon Y$ for every $j$. For sufficiently small nonzero $\varepsilon$
this yields $\|\Pi_3 v_j\|_{H^k}\ge|\varepsilon|a^j/2$.

Finally the radial action $L_D f=|D^{-1}\omega|^{-1}f(\Theta_D(\omega))$
commutes with the odd projection $Of(\omega)=(f(\omega)-f(-\omega))/2$.
For $D=b_jA_j$, its inverse $L_{D^{-1}}$ is uniformly bounded on $H^k$
by the matrix estimates above. The limiting ellipsoid $E_j=\iota^j(A)B$
has even radius, and the orthogonal projection $O$ contains the entire
degree-three space in its range. Consequently, uniformly in $j\ge0$,
\begin{equation}\label{eq:sharp-orbit-lower}
 \|\rho_{P_j}-\rho_{E_j}\|_{H^k}\ge\|L_DOv_j\|_{H^k}
 \ge c\|\Pi_3v_j\|_{H^k}\ge c'e_0m_3^{-j}.
\end{equation}

\section{Nonellipsoidal initial targets with prescribed parity limits}
\begin{proposition}[Attainment of the rate $m_3^{-j}$]\label{prop:simplex-cubic}
Identify $\mathbb R^n$ isometrically with $V=\{x\in\mathbb R^{n+1}:\sum_i x_i=0\}$,
and set $Y(\omega)=\sum_i\omega_i^3$ on its unit sphere.
For all sufficiently small $0<|\varepsilon|$, the target of radius
$1+\varepsilon Y$ has both parity limits equal to $B$. Its original iterates satisfy
\[
 (-m_3)^j(\rho_{P_j}-1)\longrightarrow Z_\varepsilon
 \quad\text{in }H^k,\qquad
 Z_\varepsilon\in\operatorname{ran}\Pi_3,\qquad
 \|Z_\varepsilon-\varepsilon Y\|_{H^k}\le C_{n,k}\varepsilon^2 .
\]
In particular $\|\rho_{P_j}-1\|_{H^k}\asymp_{n,k}|\varepsilon|m_3^{-j}$
for every $j\ge0$. In the plane, after a choice of angular origin and
rescaling $\varepsilon$, the initial radius is $1+\varepsilon\cos(3\theta)$.
\end{proposition}

\begin{proof}
On $V$, $\Delta_V\sum_i x_i^3=6\frac{n}{n+1}\sum_i x_i=0$;
the cubic is nonzero at $(n,-1,\ldots,-1)$. Its small radial perturbation
is smooth and strictly convex. Coordinate permutations preserve the target
and, by orthogonal equivariance, every iterate. Their only fixed vector in
$V$ is zero and their invariant quadratic forms on $V$ are scalar:
extend a form by zero on $V^\perp$ and observe that its matrix has constant
diagonal and constant off-diagonal entries. Thus each centroid is zero,
each covariance is scalar, and the invariant limiting ellipsoids of
Theorem~\ref{thm:orbit} are balls of volume $|B|$.

Write $v_j=\rho_{P_j}-1$, $a=m_3^{-1}$ and $R_j=v_{j+1}-Mv_j$.
The upper bound in Theorem~\ref{thm:orbit} gives
$\|v_j\|_{H^k}\le C|\varepsilon|a^j$. By \eqref{eq:strongsupport}
and Lemma~\ref{lem:nd-chart},
\[
 \|R_j\|_{H^k}\le C\|v_j\|_{H^k}^{1+\alpha},\qquad
 \|\Pi_3 R_j\|_{H^k}\le C\|v_j\|_{H^k}^2 .
\]
For the second bound use the quadratic estimate for $\rho-h$ in
$H^{k+\alpha-1}$ in the proof of that lemma, before interpolation;
all Sobolev norms are equivalent on $\operatorname{ran}\Pi_3$.
Since $\Pi_3M=-a\Pi_3$, the increments of $(-a)^{-j}\Pi_3v_j$
are bounded by $C\varepsilon^2 a^{j-1}$. Their sum converges, so every
partial sum, as well as its limit $Z_\varepsilon$, differs from
$\Pi_3v_0=\varepsilon Y$ by at most $C\varepsilon^2$. This gives the
claimed lower bound uniformly in $j$.

Finally, on permutation-invariant functions orthogonal to degree three,
$M$ has norm at most $m_4^{-1}<a$: the constant multiplier vanishes
and degrees one and two have no invariant harmonics. For
$t_j=a^{-j}\|(I-\Pi_3)v_j\|_{H^k}$ this gives
$t_{j+1}\le(m_4a)^{-1}t_j+C|\varepsilon|^{1+\alpha}a^{\alpha j-1}$.
The ratio is strictly below one and the forcing tends to zero, so $t_j\to0$.
\end{proof}

Consider a body $K_\varepsilon$ of radial function
\[
 1+\varepsilon\left(\sum_{i=1}^n\theta_i^4-\frac{3}{n+2}\right)
 \qquad(\theta\in\mathbb S^{n-1}).
\]
The parenthesis is the restriction of the homogeneous harmonic polynomial
$\sum_i x_i^4-3|x|^4/(n+2)$, as is seen by taking its Laplacian.
For small nonzero $\varepsilon$ the radial graph is strictly convex
by $C^2$ closeness to the sphere, and centered by symmetry. Every
iterate is invariant under coordinate permutations and independent
sign changes, by orthogonal equivariance. An invariant ellipsoid has
diagonal defining matrix by sign symmetry and equal diagonal entries
by permutation symmetry. Thus an ellipsoid with these symmetries must
be a ball. Both limits in Theorem~\ref{thm:orbit} have the volume of
$B$, so both equal $B$. The initial body has the same symmetries, but
its radii at $e_1$ and at $(1,\ldots,1)/\sqrt n$ differ by
$\varepsilon(1-1/n)$. This rules out an ellipsoid for $K_\varepsilon$.
No finite iterate is an ellipsoid:
if the source of a reconstruction is an ellipsoid, affine covariance of
the equation and uniqueness of the Dirichlet eigenfunction up to amplitude
\cite{Le} show that its gradient image, the preceding target, is also an
ellipsoid.

More generally fix $D\in SL(n,\mathbb R)$. Starting at
$D K_\varepsilon$ gives limiting ellipsoids $DB$ and
$D^{-\mathsf T}B$. Indeed the exact affine identity in the proof of
Theorem~\ref{thm:orbit} applies $D$ to all even and $D^{-\mathsf T}$
to all odd iterates of $K_\varepsilon$. Even for a large fixed $D$,
the radial action and pullback on the sphere are bounded in $H^k$
with a constant depending on $D$. In dimension five,
$D=\operatorname{diag}(a,a,a,a,a^{-4})$, $a>1$, yields a nonellipsoidal
example with distinct reciprocal limits and explicitly prescribed axes.

\section*{Scope and verification}
The conclusion uses a small high-order radial Sobolev norm at fixed
dimension. A Hausdorff-near target, or an arbitrary orbit that has not
entered such an affine chart, requires an additional estimate.
The weighted harmonic product bound and the overlap inverse are the
principal local estimates in this derivation.
This research note was prepared with AI assistance for independent
mathematical review.

\end{document}